\documentclass{jgcc} 


\usepackage{hyperref}
\usepackage{orcidlink}
\theoremstyle{plain} 

\begin{document}
		
		\title[Andrews-Curtis Groups for Graph Groups]{Andrews-Curtis Groups \\for Partially Commutative Groups}

		\author[I.M.~Buchinskiy]{Ivan M. Buchinskiy\, 
			\orcidlink{0000-0001-8637-9127} 
		}	
		\address{Omsk Department of Sobolev Institute of Mathematics, Siberian Branch of the Russian Academy of Sciences, Omsk, 644099, Russian Federation}	
		\email{buchvan@mail.ru}  

		%
		%
		%
		%

		
		
		
		
		\begin{abstract}
			\noindent In this paper, for an arbitrary partially commutative group $G_\Gamma$, we investigate the natural epimorphism $\lambda_{G_\Gamma,k} : FAC_k(G_\Gamma) \rightarrow AC_k(G_\Gamma)$, where $FAC_k(G_\Gamma)$ is the full Andrews-Curtis group of $G_\Gamma$, $AC_k(G_\Gamma)$ is the Andrews-Curtis group of $G_\Gamma$. Note that we only consider those $k$ for which $N_k(G_\Gamma) \ne \emptyset$, where $N_k(G_\Gamma)$ is the set of all $k$-tuples in $G_\Gamma^K$ which normally generate $G_\Gamma$.
			The main result of this paper is that $\lambda_{G,k}$ is an isomorphism for any partially commutative group $G_\Gamma$. As an intermediate result, we prove that if
			$G_\Gamma$ is a non-abelian, directly indecomposable, partially commutative group, then $FAC_k(G_\Gamma)$ acts faithfully on every nontrivial orbit of $G_\Gamma^k$. In addition, we show that if for an arbitrary non-trivial group $G$ it is true that $G \ast \langle x_1, \ldots, x_k \rangle$ is $G$-separated by $G$, then $FAC_k(G)$ acts faithfully on every nontrivial orbit of $G^k$. At the end of this paper, we note that if $G \ast \langle x_1, \ldots, x_k \rangle$ is $G$-separated by $G$, then $FAC_k(G)$ can be exactly represented by some proper subgroup of the group of $G$-automorphisms of $G \ast \langle x_1, \ldots, x_k \rangle$.
		\end{abstract}


	\maketitle

	\section*{Introduction}\label{S:one}
	
	In 1965 \cite{AC}, Andrews and Curtis formulated a conjecture (AC conjecture, ACC) which states that $\langle x_1, \ldots, x_k \ | \ u_1, \ldots, u_k \rangle$ represents the trivial group if and only if $(u_1, \ldots, u_k)$ is AC-equivalent to $(x_1, \ldots, x_k)$. By AC-equivalence we mean the existence of a finite sequence of elementary AC-transformations by which we can obtain $(x_1, \ldots, x_k)$ from $(u_1, \ldots, u_k)$. Elementary AC-transformations are Nielsen transformations augmented by conjugations. AC conjecture is of interest in topology and group theory. A topological interpretation of this conjecture was given in the original paper \cite{AC}.
	
	In 1985 \cite{AK}, Akbulut and Kirby proposed a series of potential counterexamples $AK(n) = \langle x, y \ | \ x^n = y^{n+1}, xyx = yxy \rangle$ for the case $k = 2$.
	It was later shown \cite{MiasnikovAD, MyasnikovMyasniovShpilrain} that $AK(2)$ is not a counterexample. The question remains open for $n \ge 3$. Note that from the results of \cite{HaRam}, $AK(3)$ is the shortest (by the total length of relations) potential counterexample to  ACC. Note that other series of potential counterexamples to ACC are also known \cite{BurMac, MilSchupp, MyasnikovMyasniovShpilrain}. In \cite{Brid} it was shown that AC trivializations can be complex and exponentially long, so brute-force search algorithms do not work easily. It should be noted that methods of Reinforcement Learning are currently being actively used to refute potential counterexamples to the conjecture \cite{ShehMedMarFagLewGruQiKucWangGuk}, as well as in automated theorem proving \cite{Lis}.
	
	To find a counterexample to ACC, many papers \cite{BorKhuMyas, BorLuMyas, GM, Guy, Myas1984, Rom} propose studying the group structure
	of AC-transformations in an arbitrary group $G$ and applying this knowledge to ACC. For example, if the representation $AK(3)$ is not AC-trivializable in $G$, then it is not
	AC-trivializable in $F_2$, and therefore ACC does not work. Thus, in connection with ACC, Andrews-Curtis groups are considered. 
	
	AC-transformations can be defined for any group $G$. Let $k \ge 2$ is a natural number and $G^k$ is the direct power of $k$ copies of $G$. For $g, h \in G$, we will denote $h^{-1} g h$ by $g^h$. The following are the \textit{elementary Andrews-Curtis transformations} (or \textit{AC-moves}) on $G^k$:
	\begin{enumerate}
		\item[($R_{ij}^{\pm 1}$)] $(u_1, \ldots, u_i, \ldots, u_k) \longrightarrow (u_1, \ldots, u_i \cdot u_j^{\pm 1}, \ldots, u_k)$, $i \ne j$;
		
		\item[($L_{ij}^{\pm 1}$)] $(u_1, \ldots, u_i, \ldots, u_k) \longrightarrow (u_1, \ldots, u_j^{\pm 1} \cdot u_i, \ldots, u_k)$, $i \ne j$;
		
		\item[($I_i$)] $(u_1, \ldots, u_i, \ldots, u_k) \longrightarrow (u_1, \ldots, u_i^{-1}, \ldots, u_k)$;
		
		\item[($C_{i, w}$)] $(u_1, \ldots, u_i, \ldots, u_k) \longrightarrow (u_1, \ldots, u_i^w, \ldots, u_k)$, $w \in G$.
	\end{enumerate}
	Transformations $R_{ij}^{\pm 1}, L_{ij}^{\pm 1}, I_i$ are also called \textit{elementary Nielsen transformations}. A composition of finitely many elementary Andrews-Curtis transformations is called an \textit{AC-transformation}. Likewise a composition of elementary Nielsen transformations is a \textit{Nielsen transformation}. It is obvious that AC-transformations are invertible. The group they generate is $FAC_k(G)$, the \textit{full Andrews-Curtis group} of $G$ of rank $k$. 
	
	\begin{rem}\label{remark:e}
		For any $k \ge 1$ and for any $\alpha \in FAC_k(G)$, $\alpha(\underbrace{e, \ldots, e}_k) = (\underbrace{e, \ldots, e}_k)$. Throughout what follows, we will call this orbit \textit{trivial}.
	\end{rem}
	
	Let $N_k(G)$ denote the set of all $k$-tuples in $G^k$ that normally generate $G$. We will consider only those $k$ for which $N_k(G) \ne \emptyset$. Every elementary AC-transformation induces a bijection on $N_k(G)$. The subgroup of $Sym(N_k(G))$ generated by these bijections is called the \textit{Andrews-Curtis group} (\textit{AC group}) of $G$, denoted by $AC_k(G)$. The AC conjecture can be stated as follows: for every free group $F$ of rank $k \ge 2$ the Andrews-Curtis group $AC_k(F)$ acts transitively on the set $N_k(F)$. The set $N_k(G)$ can be quite complex compared to the set $G^k$. For example, it is known that there is no algorithm for determining whether a group defined by a finite representation is trivial \cite{Ad, Rab}. Whether such an algorithm exists for balanced representations is an open
	and difficult problem (see \cite{BaumMyasShpil}). This implies that the set $N_k(F)$ is computably enumerable, but
	it is unknown whether it is computable. On the other hand, if $G$ is finitely generated with a decidable
	word problem, then the set $G^k$
	is computable. In particular, the set $F^k$
	is computable. Therefore, it is perhaps easier to study the group $FAC_k(G)$ than $AC_k(G)$.
	The restriction of a bijection $\alpha \in FAC_k(G)$ onto the set $N_k(G)$ gives a bijection $\overline{\alpha} \in AC_k(G)$. It is easy to see that the map $\alpha \rightarrow \overline{\alpha}$ gives rise to an epimorphism
	\[\lambda_{G,k} : FAC_k(G) \rightarrow AC_k(G).\]
	
	\noindent
	\textbf{General Problem 1.} \textit{For a given group $G$ and $k \ge 2$, describe the kernel of the epimorphism $\lambda_{G,k} : FAC_k(G) \rightarrow AC_k(G)$.}
	
	
	In particular, based on \cite{GM}, the following problem can be considered.
	
	\begin{prob}\label{problem:faith}
		For which groups $G$ does $FAC_k(G)$ act faithfully on every non-trivial orbit in $G^k$?
	\end{prob}
	
	Based on General Problem 1, a more specific one is known \cite[Second point of Problem 6.2]{Rom}, to which this paper is devoted.
	
	\begin{prob}[\cite{Rom}]\label{problem:Rom}
		For which $k$-generated partially commutative groups $G_\Gamma$, $\lambda_{G_\Gamma, k}$ is an isomorphism?
	\end{prob}
	
	Let us recall that \textit{partially commutative} (or graph, or right-angled Artin) \textit{groups} are groups that have for some simple graph $\Gamma$ a presentation $\langle X \ | \ E \rangle$, where $X$ is the set of vertices of $\Gamma$, and $E = \{[x_i, x_j] \ | \ x_i, x_j \in X \text{ such that } x_i \text{ is adjacent to } x_j \text{ in } \Gamma\}$. The partially commutative group corresponding to the graph $\Gamma$ is denoted by $G_\Gamma$.
	
	In \cite[Problem 5.3]{GM} a stronger problem was formulated as a specification of Problem \ref{problem:faith}.
	
	\begin{prob}[\cite{GM}]\label{problem:GM}
		Let $G$ be a partially commutative group. Is it true that $FAC_k(G)$ acts faithfully on every non-trivial orbit in $G^k$?
	\end{prob}

	In this paper, in Theorem \ref{theorem:faith_for_graph} from Section \ref{sec:separation}, we describe all partially commutative groups for which the answer to Problem \ref{problem:GM} is affirmative. 
	Theorem \ref{theorem:for_direct_products} from Section \ref{sec:main} is the main result of this paper. It solves the Problem \ref{problem:Rom} for all partially commutative groups, regardless of their answer to the Problem \ref{problem:GM}.
	In the final Section \ref{sec:automorphisms}, we present Lemma \ref{lemma:G-auto}, which describes in some cases the possibility of representing $FAC_k(G)$ in the group of $G$-automorphisms of the group of equations $G[x_1, \ldots, x_k] = G \ast \langle x_1, \ldots, x_k \rangle$ \cite{BaumMyasRem}.
	
	We would also like to remind you of other existing open problems noted in \cite{Rom, GM} that may be of interest.
	
	\section{Preliminaries}
	
	In this section we will present some facts that are already known or can be easily obtained from known results. We will recall some concepts immediately before they first appear in the text.
	
	The following proposition, used, for example, in \cite[Corollary 2.2]{GM} for torsion-free non-elementary hyperbolic groups, is obvious.
	\begin{prop}\label{propos:faihfully-implies-isomorphism}
		Let $G$ be an arbitrary non-trivial group, $k \ge 2$. If $FAC_k(G)$ acts faithfully on every non-trivial orbit in $G^k$, then $\lambda_{G, k} : FAC_k(G) \rightarrow AC_k(G)$ is an isomorphism.
	\end{prop}
	
	Let $G$ be an arbitrary non-trivial group. Let us note the following obvious statements for any $g, h \in G$:
	\begin{itemize}
		\item if $g h^{\pm 1} = g$ then $h = e$;
		\item if $h^{\pm 1} g = g$ then $h = e$;
		\item if $g = g^{-1}$ then $g^2 = e$ (so if $G$ is torsion-free group, then $g = e$);
		\item if $h^{-1} g h = g$ then $[g, h] = e$.
	\end{itemize}

	If $G$ is an abelian group $G$ then every element of $FAC_k(G)$ is a homomorphism of $G^k$. Therefore, the fixed points of $\alpha \in FAC_k(G)$ form a subgroup of $G^k$. If $\alpha$ fixes the orbit of $\overline{u} = (u_1, \ldots, u_k) \in G^k$ with $u_i \ne 0$, then it fixes $R_{ji} \overline{u} - \overline{u} = u_i e_j$ for every $j \ne i$.
	
	\begin{rem}\label{remark:faith_for_abelian}
		If $G$ is an abelian torsion-free group then, for any $k \ge 1$, $FAC_k(G)$ acts faithfully on every non-trivial orbit in $G^k$. Indeed, in the notation above, since the group is torsion-free, a subgroup of fixed points of $\alpha$ is closed under taking roots and $\alpha$ fixes every $e_j$ and hence everything. Below is an Example \ref{example:Z4} of an abelian torsion group for which this breaks down.
	\end{rem}
	
	\begin{exa}\label{example:Z4}
		Let $G = \mathbb{Z} / 4$ and $k \ge 1$. An AC-transformation $I_1 \ne e$ fixes the orbit of $(2, 0, \ldots, 0)$ pointwise, because that orbit consists of $2$-torsion $k$-tuples.
	\end{exa}
	
	\begin{rem}\label{remark:isomorph_for_abelian}
		If $G$ is an abelian group, then, for any $k \ge 1$, $\lambda_{G,k}$ is an isomorphism. Indeed, if $G$ is torsion-free, then it is follows from Remark \ref{remark:faith_for_abelian} and Proposition \ref{propos:faihfully-implies-isomorphism}. Let's assume that $G$ is an arbitrary abelian group and $\lambda_{G,k}(\alpha) = e$, i.\,e., $\alpha(\overline{u}) = \overline{u}$ for any $\overline{u} = (u_1, \ldots, u_k) \in N_k(G)$. Then, from the reasoning before Remark \ref{remark:faith_for_abelian}, $\alpha(u_i e_j) = u_i e_j$ for any $i \ne j$. Note that the last condition $i \ne j$ is actually unimportant, since if $(u_1, \ldots, u_i, \ldots, u_j, \ldots, u_k) \in N_k(G)$, then $(u_1, \ldots, u_j, \ldots, u_i, \ldots, u_k) \in N_k(G)$. Since every $\overline{u} \in N_k(G)$ by definition generates $G$ as a normal subgroup and the fact that the set of all fixed points in an abelian group forms a subgroup, we obtain that $\alpha = e$.
	\end{rem}
	
	\begin{prop}\label{propos:non-faithuflly_on_direct}
		Let $H_1$ and $H_2$ are arbitrary non-trivial groups such that $H_1 \times H_2$ is non-abelian. Then, for every $k \ge 1$, $FAC_k(H_1 \times H_2)$ does not act faithfully on at least one non-trivial orbit.
	\end{prop}
	
	\begin{proof}
		Let $h_1$ be a non-central in a non-abelian factor (say $H_1$). Then $C_{1, (h_1, e)} \ne 1$ fixes pointwise the orbit of $(\underbrace{(e, h_2), \ldots, (e, h_2)}_k)$ for every $h_2 \in H_2$. That orbit stays inside $H_2^k$ because $H_2$ is normal.
	\end{proof}
	
	
	
	Recall that a $G$-group $H$ is called a \textit{$G$-separated} (\textit{$G$-discriminated}) by a $G$-group $K$ if for every non-trivial element $h \in H$ (every finite set of non-trivial elements $H_0$) there exists a $G$-homomorphism $\varphi : H \rightarrow K$ such that $\varphi(h) \ne e$ ($\varphi(h) \ne e$ for every $h \in H_0$).
	
	The following result is known from \cite[Theorem 4.18]{CK}.
	
	\begin{thm}\label{th:ck}
		Let $G_\Gamma$ be a non-abelian directly indecomposable partially commutative group. Then $G_\Gamma[x_1, \ldots, x_k] = G_\Gamma \ast \langle x_1, \ldots, x_k \rangle$ is $G_\Gamma$-discriminated by $G_\Gamma$ for any $k \ge 1$.
	\end{thm}
	
	The following corollary, known as \cite[Corollary 4.20]{CK}, proves (using Theorem \ref{th:ck}) the triviality of identities in $G_\Gamma[X]$.
	
	\begin{cor}\label{cor:ck}
		Let $G_\Gamma$ be a non-abelian directly indecomposable partially commutative group, $k \ge 1$, $|X| = k$. Then, for any $w(X) \in G_\Gamma[X]$, 
		\[G_\Gamma \models \forall g_1 \ldots \forall g_k (w(g_1, \ldots, g_k) = e) \iff G_\Gamma[X] \models w(X) = e,\] 
		i.\,e., only the trivial equation has the whole set $G_\Gamma^k$ as its solution.
	\end{cor}
	
	In fact, in Corollary \ref{cor:ck} the statement was proven in \cite[Corollary 4.20]{CK} for arbitrary groups. Furthermore, the converse statement also holds when replacing discriminability with separability. Let us present it with proof.
	
	\begin{lem}\label{lemma:sep_eq}
		Let $G$ be an arbitrary group, $k \ge 1$, $|X| = k$. Then $G[X]$ is $G$-separated by $G$ if and only if the following equivalence holds for any $w(X) \in G[X]$:
		\[G \models \forall g_1 \ldots \forall g_k(w(g_1, \ldots, g_k) = e) \iff G[X] \models w(X) = e,\]
		i.\,e., only the trivial equation has the whole set $G^{k}$ as its solution.
	\end{lem}
	
	\begin{proof}
		$\Rightarrow$. Repeats the proof of \cite[Corollary 4.20]{CK}.  Since $G[X]$ is $G$-separated by G, if the word $w(X)$ is a non-trivial element of $G[X]$, then there exists a $G$-homomorphism $\varphi : G[X] \rightarrow G$ such that $\varphi(w(X)) \ne e$. Then $w(\varphi(X)) \ne e$ in $G$, which means that the $k$-tuple $\varphi(X) \in G^k$ is not a solution to the non-trivial equation $w(X)$.
		
		$\Leftarrow$. Suppose $G[X]$ is not $G$-separated by $G$. Then there is a non-trivial word $w(X) \in G[X]$ such that, for any $G$-homomorphism $\varphi : G[X] \rightarrow G$, $\varphi(w(X)) = e$. Thus, this non-trivial equation $w(X)$ has as solutions all elements of $G^{k}$.
	\end{proof}
	
	\section{$G$-separation property}\label{sec:separation}
	
	In this section, while studying Problem \ref{problem:GM}, we will note some connection with the property that $G[X]$ is $G$-separated by $G$.
	
	The following lemma is a generalization of \cite[Theorem 2.1]{GM} and \cite[Corollary 2.2]{GM}.
	
	\begin{lem}\label{lemma:sep_faithfull_lambda}
		Let $G$ be an arbitrary non-trivial group. Then, for any $k \ge 2$, the following two statements are equivalent:
		\begin{enumerate}
			\item[1)] $G[x_1, \ldots, x_k]$ is $G$-separated by $G$.
			\item[2)] $G[x]$ (one variable) is $G$-separated by $G$.
		\end{enumerate}
		If at least one of 1)-2) is true, then $FAC_k(G)$ acts faithfully on every non-trivial orbit in $G^k$.
	\end{lem}
	
	\begin{proof}
		1) $\iff$ 2). A separation in $k \ge 1$ variables implies separation in one variable, through the retraction $G[x_1, \ldots, x_k] \rightarrow G[x]$. The converse is true, for example, following \cite[Remark 5.1]{HullOsin}.
		The last statement follows conceptually from Lemma \ref{lemma:sep_eq}, \cite[Lemma 4.1]{GM} and \cite[Proof of Theorem 2.1]{GM}. Indeed, let us repeat \cite[Proof of Theorem 2.1]{GM} almost verbatim. Let $\alpha \in FAC_k(G)$, and $\alpha$ fixes all elements in the orbit of $\overline{u} = (u_1, \ldots, u_k) \in G^k$ pointwise. It suffices to show that if $\alpha \in FAC_k(G)$ fixes all conjugates of $\overline{u}$, i.\,e., all $k$-tuples $(u_1^{h_1}, \ldots, u_k^{h_k})$ as the $h_i$'s run over all elements of $G$, then $\alpha = e$.
		By \cite[Lemma 4.1]{GM}, there are group words $w_i(x_1, \ldots, x_k)$ over $G[X]$ such that
		\[\alpha(v_1, \ldots, v_k) = (w_1(v_1, \ldots, v_k), \ldots, w_k(v_1, \ldots, v_k))\]
		for all $\overline{v} \in G^k$. By hypothesis, $w_i(u_1^{d_1}, \ldots, u_k^{d_k}) = u_i^{d_i}$ for all $i$ and for all $d_1, \ldots, d_k \in G$. By Lemma \ref{lemma:sep_eq}, 
		\begin{equation}\label{eq:conj_trivial}
			w_i(u_1^{x_1}, \ldots, u_k^{x_k}) = u_i^{x_i} \text{ in } G[X].
		\end{equation}
		By properties of free products, there is an $G$-endomorphism $f : G[X] \rightarrow G[X]$ which maps each $x_i$ to $u_i^{x_i}$. A straightforward argument shows that $f$ is injective. Hence Equation (\ref{eq:conj_trivial}) implies $w_i(x_1, \ldots, x_k) = x_i$. Thus $\alpha = e$ as desired.
	\end{proof}
	
	The following example shows that the converse of the last sentence of Lemma \ref{lemma:sep_faithfull_lambda} is not true in general.
	
	\begin{exa}
		Let $G = \mathbb {Z}$, $k \ge 1$. By Remark \ref{remark:faith_for_abelian}, the group $FAC_k(\mathbb{Z})$ acts faithfully on every non-trivial orbit. At the same time, the commutator $[a, x_1]$ is non-trivial in $\mathbb{Z} \ast F(X)$ but vanishes under every evaluation.
	\end{exa}
	
	
	Recall that a group $G$ is called a \textit{domain} if for any $a, b \in G \setminus \{e\}$ there exists $g \in G$ such that $[a, g^{-1} b g] \ne e$.
	
	\begin{lem}\label{lemma:domain_iff_separated}
		Let $G$ be an arbitrary group. If $G$ is not a domain then $G[x_1, \ldots, x_k]$ is not $G$-separated by $G$ for every $k \ge 1$.
	\end{lem}
	
	\begin{proof}
		Let $G$ is not a domain, that is, there exist $a, b \in G \setminus \{e\}$ such that the equation $w(x) = [a, x^{-1} b x]$ has as a solution any element of $G$. But on the other hand, since the variable $x$ is from a free factor in $G \ast \langle x \rangle$, then $w(x) \ne e$ in $G[x]$. The statement for a larger number of variables follows from the equivalence 1) $\iff$ 2) from Lemma \ref{lemma:sep_faithfull_lambda}.
	\end{proof}
	
	The following theorem describes all partially commutative groups for which the answer to Problem \ref{problem:GM} is positive. In particular, this theorem generalizes \cite[Theorem A]{Rom}.
	
	\begin{thm}\label{theorem:faith_for_graph}
		Let $G_\Gamma$ be a non-trivial partially commutative group. Then the following four statements are equivalent:
		\begin{enumerate}
			\item[1)] for any $k \ge 1$ and $|X| = k$, $G_\Gamma[X]$ is $G_\Gamma$-separated by $G_\Gamma$;
			\item[2)] $G_\Gamma$ is a domain;
			\item[3)] $G_\Gamma$ is a non-abelian and directly indecomposable;
			\item[4)] the graph $\Gamma$ contains more than one vertex and $\Gamma$ is not a join of graphs with disjoint sets of vertices.
		\end{enumerate}
		In addition, $G_\Gamma$ satisfies any of these statements or $G_\Gamma$ is an abelian if and only if, for any $k \ge 2$, $FAC_k(G_\Gamma)$ acts faithfully on every non-trivial orbit in $G_\Gamma^k$.
	\end{thm}
	
	\begin{proof}
		1) $\iff$ 2). It follows from Theorem \ref{th:ck} and Lemma \ref{lemma:domain_iff_separated}.
		
		2) $\iff$ 3). This is essentially \cite[Theorem 4.16]{CK}.
		
		3) $\iff$ 4). It follows from \cite[Theorem 2]{T} and the fact that $G_\Gamma$ is non-abelian by assumption in 3).
		
		Let's show the last sentence of this theorem. Let $G_\Gamma$ satisfy the statement 1). Then, by Lemma \ref{lemma:sep_faithfull_lambda}, $FAC_k(G_\Gamma)$ acts faithfully on every non-trivial orbit in $G_\Gamma^k$. If $G_\Gamma$ is abelian, then this also follows from Remark \ref{remark:faith_for_abelian}. If $G_\Gamma$ is non-abelian and directly decomposable, then the non-faithuflly action of $FAC_k(G_\Gamma)$ follows from Proposition \ref{propos:non-faithuflly_on_direct}.
	\end{proof}
	
	However, in the next section we prove Theorem \ref{theorem:for_direct_products}, which “positively” solves Problem \ref{problem:Rom} for all partially commutative groups, namely, we prove that $ker \lambda_{G_\Gamma, k} = \{e\}$ for any partially commutative group $G_\Gamma$.
	
	\section{On the isomorphism $\lambda_{G_\Gamma, k}$ for partially commutative groups}\label{sec:main}
	
	Recall that we consider only those $k$ for which $N_k(G) \ne \emptyset$.
	
	We need the following observation.
	\begin{clm}\label{claim:projections}
		Let $G$ be an arbitrary directly decomposable group, and 
		\begin{equation}\label{equation:direct_product}
			G = H_1 \times \cdots \times H_n \times \mathbb{Z}^r,
		\end{equation}
		where each $H_i$ is a non-abelian directly indecomposable group. Then for every direct factor $K$ appearing in (\ref{equation:direct_product}), the natural projection $\pi_K : G^k \rightarrow K^k$ satisfies 
		\begin{equation}\label{eq:pi_Nk}
			\pi_K(N_k(G)) = N_k(K).
		\end{equation}
	\end{clm}
	\begin{proof}
		Let $H_i^{\mathrm{ab}}$ is an abelianization of $H_i$ and $d_i = rank (H_i^{\mathrm{ab}})$. Then $G^{\mathrm{ab}} \cong \mathbb{Z}^{d_1 + \cdots + d_n + r}$. Let $d = d_1 + \cdots + d_n + r$. Since a normally generating $k$-tuple must generate the abelianization, $N_k(G) \ne \emptyset$ implies $k \ge d$. 
		
		Let $\overline{v} = (v_1, \ldots, v_k) \in N_k(H_i)$. The images of $v_1, \ldots, v_k$ in abelianization generate $\mathbb{Z}^{d_i}$. Hence, by applying Nielsen transformations, we can assume that their abelianization vectors are $e_1, \ldots, e_{d_i}, \underbrace{0, \ldots, 0}_{d - d_i}$. In the remaining direct factors, choose their standard generating sets and place these generators in the remaining $d - d_i$ coordinates. For the resulting $k$-tuple $\overline{u} = (u_1, \ldots, u_k) \in G^k$ the following conditions hold:
		\begin{itemize}
			\item the projection to $H_i$ normally generates $H_i$;
			\item the projection to every other factor normally generates that factor;
			\item the images of $u_1, \ldots, u_k$ in abelianization generate $G^{\mathrm{ab}}$.
		\end{itemize}
		These conditions imply that $\overline{u}$ normally generates $G$. Indeed, let $N =  \langle \langle u_1, \ldots, u_k  \rangle \rangle_{G}$. For every direct factor $K$ appearing in (\ref{equation:direct_product}), denote by $\tau_K:K\hookrightarrow G$ its canonical embedding.
		For every $g\in K$ and every $j=1,\ldots,k$, we have
		\[
		[u_j,\tau_K(g)]
		=\tau_K([\pi_K(u_j),g])\in N\cap\tau_K(K).
		\]
		Since the projections of $\overline u$ normally generate each direct factor, it follows that, modulo the subgroup generated by these commutators, all elements $\pi_K(u_j)$ are central and normally generate the corresponding quotient of $K$. Consequently, this quotient is abelian, and hence
		$
		\tau_K(K')\le N.
		$
		Therefore,
		\[
		G'
		=H_1'\times\cdots\times H_n'\times{1}
		\le N.
		\]
		On the other hand, since the images of $u_1,\ldots,u_k$ generate $G^{\mathrm{ab}}$, we have
		$
		N G'=G.
		$
		It follows that $N=G$, so $\overline u\in N_k(G)$.
		Finally, applying the inverse Nielsen transformation to $\overline u$ gives a tuple in $N_k(G)$ whose projection to $H_i$ is precisely the original tuple $\overline v$. The same argument applies to the abelian factor $\mathbb Z^r$.
	\end{proof}
	
	The following theorem solves the Problem \ref{problem:Rom} for all partially commutative groups.
	
	\begin{thm}\label{theorem:for_direct_products}
		Let $G_\Gamma$ is an arbitrary partially commutative group. Then, for any $k \ge 2$ such that $N_k(G_\Gamma) \ne \emptyset$, $\lambda_{G_\Gamma, k} : FAC_k(G_\Gamma) \rightarrow AC_k(G_\Gamma)$ is an isomorphism.
	\end{thm}
	
	\begin{proof}
		If $G_\Gamma$ is abelian or non-abelian and directly indecomposable, then the required follows from Theorem \ref{theorem:faith_for_graph} and Proposition \ref{propos:faihfully-implies-isomorphism}. Let $G_\Gamma$ is a non-abelian and directly decomposable partially commutative group, and $G_\Gamma$ has the same form as in the equality (\ref{equation:direct_product}). Let $\alpha \in ker \lambda_{G_\Gamma, k}$. Every AC-transformation on $G_\Gamma^k$ induces an AC-transformation on each direct factor. Thus $\alpha$ induces transformations $\alpha_i \in FAC_k(H_i)$ and $\alpha_0 \in FAC_k(\mathbb{Z}^r)$. By (\ref{eq:pi_Nk}) in Claim \ref{claim:projections}, since $\alpha$ fixes every $k$-tuple in $N_k(G_\Gamma)$, each $\alpha_i$ fixes every $k$-tuple in $N_k(H_i)$. By Theorem \ref{theorem:faith_for_graph}, $\alpha_i = e$ for any $i = \overline{1, n}$. By Remark \ref{remark:isomorph_for_abelian}, $\alpha_0 = e$. We have now established that the projection of $\alpha(\overline{u})$ onto every direct factor coincides with the projection of $\overline{u}$, for every $\overline{u} \in G_\Gamma^k$. It follows that $\alpha(\overline{u}) = \overline{u}$ for any $\overline{u} \in G_\Gamma^k$. Hence $\alpha = e$ in $FAC_k(G_\Gamma)$. Thus $ker \lambda_{G_\Gamma, k} = \{e\}$.
	\end{proof}
	
	It should be noted separately that the following corollary follows from Claim \ref{claim:projections}.
	
	\begin{cor}
		If $AC_k(G)$ acts transitively on $N_k(G)$, then $AC_k(K)$ acts transitively on $N_k(K)$ for every direct factor $K$ appearing in (\ref{equation:direct_product}).
	\end{cor}
	
	The converse statement is generally not true. Indeed, it is sufficient to consider $G = A_5 \times C_5 \times C_5$, where $A_5$ is the alternating group and $C_5$ is the cyclic group of order $5$. We know from \cite[Theorem 5.2]{BorKhuMyas} that $AC_2(A_5)$ acts transitively on $N_2(A_5)$. In addition, $N_2(C_5) = \mathbb{F}_5^2 \setminus \{(0, 0)\}$. The Nielsen transformations induce the natural action of $GL_2(\mathbb{Z})$ modulo $5$. Its image contains $SL_2(\mathbb{F}_5)$, which acts transitively on the non-zero vectors. Therefore, $AC_2(C_5)$ is transitive (see also \cite{BorLuMyas}). Nevertheless, $AC_2(G)$ is not transitive. To see this, choose $s \ne 1$ in $A_5$, and consider the tuples $\mathbf{u} = ((s, \overline{1}, \overline{0}), (1, \overline{0}, \overline{1}))$ and $\mathbf{v} = ((s, \overline{2}, \overline{0}), (1, \overline{0}, \overline{1}))$. Both tuples normally generate $G$. Indeed, their projections normally generate the respective direct factors, and their images generate the abelianization $G^{\mathrm{ab}} \cong C_5 \times C_5$. However, their abelianization matrices are $M_{\mathbf{u}} = \begin{pmatrix}
	1 & 0 \\
	0 & 1
	\end{pmatrix}$ and $M_{\mathbf{v}} = \begin{pmatrix}
	2 & 0 \\
	0 & 1
	\end{pmatrix}$ over $\mathbb{F}_5$. Every AC-transformation induces either a trivial transformation on the abelianization (in the case of conjugation) or a Nielsen transformation. Consequently, the determinant of the abelianization matrix can only change by a factor of $\pm 1$. Thus, $\det M$ is an invariant of AC-equivalence up to multiplication by $-1$. But $\det M_{\mathbf{u}} = 1$, $\det M_{\mathbf{v}} = 2$ and $2 \not\equiv \pm 1 \mod 5$. Therefore $\mathbf{u} \not\sim_{AC} \mathbf{v}$, and hence $AC_2(G)$ is not transitive. We would like to point out separately \cite[Corollary 1.3]{BorLuMyas}, which shows the impossibility of constructing counterexamples to ACC using finite groups.
	
	The following definition is known from \cite{BorLuMyas}. A group $G$ is said to satisfy the \textit{generalized Andrews-Curtis conjecture} if, for any $k \ge 2$ such that $N_k(G) \ne \emptyset$, $k$-tuples $\overline{u}, \overline{v} \in N_k(G)$ are AC-equivalent in $G$ if and only if their images are AC-equivalent in the abelianization $G^{\mathrm{ab}}$. The following problem is a specification of the problem in \cite{BorLuMyas}, concerning the existence of a group that does not satisfy the generalized Andrews-Curtis conjecture.
	
	\begin{prob}
		Is there a partially commutative group that does not satisfy the generalized Andrews-Curtis conjecture?
	\end{prob}
	
	\section{$FAC_k(G)$ and $G$-automorphisms of $G[X]$}\label{sec:automorphisms}
	
	
	In \cite{Rom}, for free groups, Roman'kov noted the connection between AC groups and automorphisms of free groups. In this section, we briefly continue this discussion.
	
	Let us denote by $Aut_G(G[X])$ the group of $G$-automorphisms of $G[X]$.
	
	\begin{lem}\label{lemma:G-auto}
		Let $G$ be an arbitrary non-trivial group, $k \ge 1$, $|X| = k$, and $G[X]$ is $G$-separated by $G$. Then $FAC_k(G)$ is isomorphic to some proper subgroup of $Aut_G(G[X])$.
	\end{lem}
	
	\begin{proof}
		Recall that, by \cite[Lemma 4.1]{GM}, for any $\alpha \in FAC_k(G)$, there are group words $w_i(X)$ over $G[X]$ such that
		$\alpha(\overline{v}) = (w_1(\overline{v}), \ldots, w_k(\overline{v}))$
		for all $\overline{v} \in G^k$. We define the mapping $\tau : FAC_k(G) \rightarrow Aut_G(G[X])$ as follows: for $\alpha \in FAC_k(G)$,
		$\tau(\alpha)$ is an element of $Aut_G(G[X])$ such that $\tau(\alpha)(x_i) = w_i(x_1, \ldots, x_k)$ for each $i = \overline{1, k}$. 
		Let us show that the mapping $\tau$ is well defined. Let $\alpha, \beta \in FAC_k(G)$ such that, for all $\overline{v} \in G^k$, $\alpha(\overline{v}) = (w_{1,1}(\overline{v}), \ldots, w_{1,k}(\overline{v}))$ and $\beta(\overline{v}) = (w_{2,1}(\overline{v}), \ldots, w_{2,k}(\overline{v}))$. If $\alpha = \beta$ in $FAC_k(G)$, then $w_{1, i}(\overline{v}) = w_{2, i}(\overline{v})$ for all $\overline{v} \in G^k$ and for all $i = \overline{1, k}$. Then, since $G[X]$ is $G$-separated by $G$, $w_{1,i}(X) = w_{2,i}(X)$ for each $i = \overline{1, k}$. It is follow that $\tau(\alpha) = \tau(\beta)$.
		
		If $\alpha \in FAC_k(G)$ and $\alpha = e$, then $w_i(v_1, \ldots, v_k) = v_i$ for each $i = \overline{1, k}$. Then, since $G[X]$ is $G$-separated by $G$, $w_{i}(x_1, \ldots, x_i) = x_i$ for each $i = \overline{1, k}$ and, therefore, $\tau(\alpha) = e$. Now, suppose that for some $\alpha \in FAC_k(G)$, $\tau(\alpha) = e$. Then $w_{i}(v_1, \ldots, v_k) = v_i$ for any $v_1, \ldots, v_k \in G$ and for any $i = \overline{1, k}$. Therefore, $\alpha = e$. Thus, the mapping $\tau$ is injective. Besides this, it is easy to see that, for any $\alpha, \beta \in FAC_k(G)$, $\tau(\alpha \beta) = \tau(\alpha) \tau(\beta)$.
		
		Let us show that not every $G$-automorphism of $G[X]$ lies in $FAC_k(G)$. Let $g \in G \setminus \{e\}$, $\varphi_{1,g}$ be a $G$-automorphism of $G[X]$ such that $\varphi_{1,g}(x_1) = x_1 \cdot g$ and $\varphi_{1,g}(x_i) = x_i$ for every $i = \overline{2, k}$. Then $\alpha(u_1, \ldots, u_k) = (u_1 g, u_2, \ldots, u_k) \not\in FAC_k(G)$, since $\alpha(e, \ldots, e) = (g, e, \ldots, e)$ and Remark \ref{remark:e} is true.
	\end{proof}
	
	\begin{rem}\label{remark:not_sep_G-auto}
		The condition of Lemma \ref{lemma:G-auto} that $G[X]$ is $G$-separated by $G$ is essential. Indeed, if $G[X]$ is not $G$-separated by $G$), then a situation may arise when, for example, $C_{i, g} = e$ in $FAC_k(G)$, where $g \ne e$ (for example, $g \in Z(G) \setminus \{e\}$), but at the same time $g^{-1} x_i g \ne e$ in $G[X]$.
	\end{rem}
	
	\section*{Acknowledgment}
	\noindent The research was funded in accordance with the state task of the IM SB RAS, project FWNF-2026-0033.	
	
	The author expresses gratitude to Alexei G. Miasnikov for useful discussions during the course of this work.
	


\begin{thebibliography}{97}	
		\bibitem{Ad}
		S.\,I.~Adyan.
		\newblock On algorithmic problems in effectively complete classes of groups.
		\newblock {\em Dokl. Akad. Nauk SSSR}, 123(1):13–16, 1958.
		
		\bibitem{AK} 
		S.~Akbulut, R.~Kirby. 
		\newblock A potential smooth counterexample in dimension 4 to the Poincar\'e conjecture, the Schoenflies conjecture, and the Andrews-Curtis conjecture. 
		\newblock {\em Topology}, 24(4):375--390, 1985.
		
		\bibitem{AC} 
		J.\,J.~Andrews, M.\,L.~Curtis. 
		\newblock Free groups and handlebodies. 
		\newblock {\em Proc. Amer. Math. Soc.}, 16:192--195, 1965.
		
		\bibitem{BaumMyasRem} 
		G.~Baumslag, A.~Myasnikov, V.~Remeslennikov. 
		\newblock Algebraic Geometry over Groups I. Algebraic Sets and Ideal Theory. 
		\newblock {\em Journal of Algebra}, 219(1):16--79, 1999.
		
		\bibitem{BaumMyasShpil}
		G.~Baumslag, A.\,G.~Myasnikov, V.~Shpilrain. 
		\newblock Open problems in combinatorial group theory. Second edition. 
		\newblock In {\em Combinatorial and geometric group theory (New York, 2000/Hoboken, NJ, 2001)}, volume
		296 of Contemp. Math., pages 1--38. Amer. Math. Soc., Providence, RI, 2002.
		
		\bibitem{BorKhuMyas}
		A.\,V.~Borovik, E.\,I.~Khukhro, A.\,G.~Myasnikov. 
		\newblock The Andrews–Curtis Conjecture and Black Box Groups. 
		\newblock {\em International Journal of Algebra and Computation}, 13(4):415--436, 2003.
		
		\bibitem{BorLuMyas}
		A.\,V.~Borovik, A.~Lubotzky, A.\,G.~Myasnikov. 
		\newblock The Finitary Andrews-Curtis Conjecture. 
		\newblock In: Bartholdi, L., Ceccherini-Silberstein, T., Smirnova-Nagnibeda, T., Zuk, A.
		(eds) {\em Infinite Groups: Geometric, Combinatorial and Dynamical Aspects. Progress in Mathematics}, vol 248. Birkh¨auser Basel.
		
		\bibitem{Brid}
		M.\,R.~Bridson. 
		\newblock The complexity of balanced presentations and the Andrews-Curtis conjecture. 
		\newblock arXiv:1504.04187, 2015.
		
		\bibitem{BurMac}
		R.\,G.~Burns, O.~Macedonska. 
		\newblock Balanced Presentations of the Trivial Group. 
		\newblock Bulletin of the London Mathematical Society, 25(6):513--526, 1993.
		
		\bibitem{CK} 
		M.~Casals-Ruiz, I.\,V.~Kazachkov. 
		\newblock Elements of Algebraic Geometry and the Positive Theory of Partially Commutative Groups. 
		\newblock {\em Canadian Journal of Mathematics}, 
		62(3):481--519, 2010. doi: 10.4153/CJM-2010-035-5.
			
		\bibitem{GM} 
		R.~Gilman, A.~Myasnikov.
		\newblock Andrews-Curtis groups. 
		\newblock {\em journal of Groups, complexity, cryptology}, 
		16(1):7:1--7:7, 2025. doi: 10.46298/jgcc.2025..15972.
		
		\bibitem{Guy}
		L.~Guyot.
		\newblock On Andrews–Curtis conjectures for soluble groups. 
		\newblock {\em International J. of Algebra and Comput.}, 28(1):97–113, 2018.
		
		\bibitem{HaRam}
		G.~Havas, C.~Ramsay. 
		\newblock Breadth-first search and the Andrews-Curtis conjecture.
		\newblock {\em International Journal of Algebra and Computation}, 13(1):61--68, 2003.
		
		\bibitem{HullOsin} 
		M.~Hull, D.~Osin. 
		\newblock Transitivity degrees of countable groups and acylindrical hyperbolicity. 
		\newblock {\em Isr. J. Math.}, 216:307--353, 2016. 
		
		\bibitem{Lis}
		A.~Lisitsa. 
		\newblock New Andrews-Curtis trivializations for Miller-Schupp group presentations. 
		\newblock {\em Ex. Countex.}, 6:Paper No. 100168, 3, 2024.
		
		\bibitem{MiasnikovAD} 
		A.\,D.~Miasnikov. 
		\newblock Genetic algorithms and the Andrews-Curtis conjecture.
		\newblock {\em Internat. J. Algebra Comput.}, 9(6):671--686, 1999.
		
		\bibitem{MilSchupp}
		C.\,F.~Miller, P.~Schupp. 
		\newblock  Some presentations of the trivial group. 
		\newblock Contemp. Math., Amer. Math. Soc., 250:113--115, 1999.
		
		\bibitem{MyasnikovMyasniovShpilrain} 
		A.\,D.~Myasnikov, A.\,G.~Myasnikov, V.~Shpilrain. 
		\newblock On the Andrews-Curtis equivalence. 
		\newblock In {\em Combinatorial and geometric group theory (New York, 2000/Hoboken, NJm 2001)}, volume 296 of Contemp. Math., pages 183--198. Amer. Math. Soc., Providence, RI, 2002.
		
		\bibitem{Myas1984}
		A.\,G.~Myasnikov. 
		\newblock Extended Nielsen transformations and the trivial group. 
		\newblock {\em Math. Notes}, 35(4):258–261, 1984. 
		
		\bibitem{Rab}
		M.\,O.~Rabin. 
		\newblock Recursive unsolvability of group theoretic problems. 
		\newblock {\em Ann. of Math.}, 67(1):172–194, 1958.
		
		\bibitem{Rom} 
		V.~Roman’kov.
		\newblock On the Andrews-Curtis groups: non-finite presentability. \newblock arXiv:2305.11838, 2023.
		
		\bibitem{ShehMedMarFagLewGruQiKucWangGuk}
		A.~Shehper, A.\,M.~Medina-Mardones, L.~Fagan, B.~Lewandowski, A.~Gruen, Y.~Qiu, P.~Kucharski, Z.~Wang, S.~Gukov. 
		\newblock What makes math problems hard for reinforcement learning: a case study.
		\newblock In {\em The Thirty-ninth Annual Conference on Neural Information Processing Systems}, 2025. 
		
		\bibitem{T} 
		E.~Timoshenko.
		\newblock On the Decomposition of Partially Commutative Groups of Varieties and Their Defining Graphs.
		\newblock {\em Siberian Mathematical Journal}, 62(4):742--746, 2021. 
		
	\end{thebibliography}
\end{document}